\documentclass[letterpaper,10pt,conference]{ieeeconf}

\IEEEoverridecommandlockouts

\usepackage{graphicx}

\usepackage{color}

\usepackage{amsmath,amssymb,amsfonts}
\usepackage{mathrsfs}
\usepackage{mathtools}

\usepackage{amsthm}

\usepackage{subfigure}

\usepackage{url}
\usepackage{booktabs}
\usepackage{array}
\usepackage[table]{xcolor}
\usepackage{cite}

\usepackage{upgreek}
\usepackage{dsfont}
\usepackage{calc}

\let\labelindent\relax
\usepackage[shortlabels]{enumitem}

\usepackage{textcomp}

\usepackage{algorithm}
\usepackage{algpseudocode}

\usepackage{aliascnt}
\usepackage{makecell}

\usepackage{placeins}
\usepackage{float}

\graphicspath{{./figures/}{./images/}{PAPER one-point/images/}}

\definecolor{lightblue}{RGB}{90,170,255}
\definecolor{myblue}{RGB}{0,90,160}

\usepackage[
    colorlinks=true,
    linkcolor=myblue,
    citecolor=myblue,
    urlcolor=myblue
]{hyperref}

\usepackage[nameinlink,noabbrev]{cleveref}

\def\BibTeX{{\rm B\kern-.05em{\sc i\kern-.025em b}\kern-.08em
    T\kern-.1667em\lower.7ex\hbox{E}\kern-.125emX}}

\newtheoremstyle{ieee}
  {3pt}        
  {3pt}        
  {}           
  {}           
  {\itshape}   
  {}           
  { }          
  {%
    \thmname{#1}\ \thmnumber{#2}%
    \thmnote{ \textbf{\textit{(#3)}}\hspace{0pt}}%
  }

\theoremstyle{ieee}

\newtheorem{theorem}{Theorem}

\newaliascnt{lemma}{theorem}
\newtheorem{lemma}[lemma]{Lemma}
\aliascntresetthe{lemma}

\newaliascnt{corollary}{theorem}
\newtheorem{corollary}[corollary]{Corollary}
\aliascntresetthe{corollary}

\newaliascnt{proposition}{theorem}

\aliascntresetthe{proposition}

\newtheorem{remark}{Remark}
\newtheorem{assumption}{Assumption}

\newcommand*{\qedb}{\qed}
\AddToHook{env/theorem/end}{\qedb}
\AddToHook{env/lemma/end}{\qedb}
\AddToHook{env/definition/end}{\qedb}
\AddToHook{env/corollary/end}{\qedb}
\AddToHook{env/proposition/end}{\qedb}
\AddToHook{env/problem/end}{\qedb}
\AddToHook{env/remark/end}{\qedb}
\AddToHook{env/assumption/end}{\qedb}
\AddToHook{env/example/end}{\qedb}

\crefname{theorem}{Theorem}{Theorems}
\Crefname{theorem}{Theorem}{Theorems}

\crefname{lemma}{Lemma}{Lemmas}
\Crefname{lemma}{Lemma}{Lemmas}

\crefname{definition}{Definition}{Definitions}
\Crefname{definition}{Definition}{Definitions}

\crefname{corollary}{Corollary}{Corollaries}
\Crefname{corollary}{Corollary}{Corollaries}

\crefname{proposition}{Proposition}{Propositions}
\Crefname{proposition}{Proposition}{Propositions}

\crefname{problem}{Problem}{Problems}
\Crefname{problem}{Problem}{Problems}

\crefname{remark}{Remark}{Remarks}
\Crefname{remark}{Remark}{Remarks}

\crefname{assumption}{Assumption}{Assumptions}
\Crefname{assumption}{Assumption}{Assumptions}

\crefname{example}{Example}{Examples}
\Crefname{example}{Example}{Examples}

\crefname{equation}{equation}{equations}
\Crefname{equation}{Equation}{Equations}

\crefname{figure}{Fig.}{Figs.}
\Crefname{figure}{Fig.}{Figs.}

\crefname{table}{Table}{Tables}
\Crefname{table}{Table}{Tables}

\crefname{algorithm}{Algorithm}{Algorithms}
\Crefname{algorithm}{Algorithm}{Algorithms}

\crefname{section}{Section}{Sections}
\Crefname{section}{Section}{Sections}

\newcommand*{\QEDBL}{\hfill\ensuremath{\blacksquare}}

\usepackage{pifont} 
\renewcommand{\ast}{\text{\ding{86}}}

\DeclareMathAlphabet{\mymathbb}{U}{BOONDOX-ds}{m}{n}

\usepackage{colonequals}

\newcounter{cond}

\begin{document}



\title{\huge A One-Point Direct-Search Method for Online Nonconvex Optimization with Zeroth-Order Feedback}

\author{\mbox{Gaspar Robert and Gianluca Bianchin}\hfill%
\thanks{This work has been submitted to the 2027 European Control Conference (ECC)
for possible publication. Copyright may be transferred without notice, after which
this version may no longer be accessible. This work was supported in part by the FRFS WEL-T Investigator Programme
under Grant WELT-X.8004.25 and in part by the ARC Grant ``SIDDARTA''.}%
\thanks{The authors are with the ICTEAM Institute,
Université catholique de Louvain, Belgium.
Gianluca Bianchin is also with the WEL Research Institute.
E-mails: gaspar.robert@uclouvain.be and gianluca.bianchin@uclouvain.be.}%
}

\maketitle

\begin{abstract}
Time-varying optimization under zeroth-order (i.e., bandit) oracle arises in a wide range of 
online learning and control applications. In such settings, the objective evolves over time 
while only function evaluations are available. This motivates the adoption of lightweight 
optimization algorithms able to continuously adapt their decisions online. 
In this paper, we propose and analyze a new randomized one-point residual direct-search method 
for smooth nonconvex time-varying optimization. In contrast to the zeroth-order descent schemes 
commonly used in online optimization, which estimate gradients from function evaluations, our 
method follows a \textit{direct-search} scheme, whereby each decision is made by directly 
comparing the newly observed function value with the previous one. 
This eliminates the need to tune a stepsize. We establish non-asymptotic stationarity guarantees and show that the method recovers the classical $\mathcal{O}(p\varepsilon^{-2})$ zeroth-order oracle complexity scaling of analogous time-invariant methods. Numerical experiments compare the proposed one-point method with other zeroth-order schemes and illustrate regimes in which residual one-point feedback can be advantageous.
\end{abstract}


%
\section{Introduction}
\label{sec:intro}
\subsection{Motivation}
Time-varying optimization arises in applications where decisions must be continuously adapted as the underlying objective evolves. Representative examples include online learning, signal processing, robotics, and feedback optimization in dynamical systems. In many such problems, gradient information is unavailable and the objective can only be accessed through function evaluations, naturally leading to zeroth-order or bandit optimization formulations.

Direct-search methods are particularly appealing in this setting because they make decisions by 
comparing function values directly, without constructing gradient surrogates. These methods 
were originally developed for static optimization problems \cite{bergou2020stochastic}, 
and recent work has demonstrated their potential in time-varying settings \cite{GR-GB:26-arxiv}. A central limitation of the existing schemes is that they require several 
function evaluations before updating the decision, which makes them difficult to apply online 
when the objective can change between evaluations.



Motivated by this gap, in this work we propose a one-point residual direct-search method for 
online optimization. 
We provide non-asymptotic stationarity guarantees  in the smooth nonconvex setting, 
proving that the method recovers the classical $\mathcal{O}(p\varepsilon^{-2})$ complexity 
scaling of its time-invariant \cite{bergou2020stochastic} and two-point counterparts \cite{GR-GB:26-arxiv}.
The analysis relies on a residual-aware potential that jointly tracks the reference objective 
and the mismatch induced by stored oracle information. 
These findings complement existing works on randomized direct-search
for static nonconvex optimization \cite{bergou2020stochastic}, zeroth-order
online optimization based on finite-difference gradient surrogates
\cite{shames2019online}, and residual one-point feedback
\cite{zhang2022new}. To the best of the authors' knowledge, this is the first one-point direct-search method for online optimization.

\subsection{Related work}
Online optimization originates from the classical online convex
optimization framework \cite{zinkevich2003online} and has subsequently
been extended to dynamic and non-stationary environments
\cite{besbes2015nonstationary,hall2015online,mokhtari2016online}.
In the bandit setting, one- and multi-point zeroth-order schemes
typically construct randomized gradient estimators from function
evaluations; see, e.g.,
\cite{flaxman2005online,agarwal2010optimal,shames2019online}.
In nonconvex online optimization, performance is often characterized
through regret or local-regret criteria \cite{hazan2017efficient},
whereas the present work focuses on stationarity of the instantaneous
objectives.

A related line of work concerns zeroth-order optimization of static
objectives through randomized gradient surrogates. Representative
methods construct approximate first-order information using random
perturbations and finite differences
\cite{nesterov2017random}. Residual one-point feedback was introduced
in \cite{zhang2022new} and subsequently extended to online
time-varying optimization in \cite{zhang2024boosting}. 

The proposed method instead belongs to derivative-free direct-search
\cite{conn2009introduction,kolda2003optimization}. Worst-case
complexity results for classical direct-search schemes were established
in \cite{vicente2013worst,dodangeh2016worst}, while randomized
derivative-free schemes include random pursuit
\cite{stich2013optimization}, probabilistic direct-search
\cite{gratton2015direct}, and the stochastic three-points method
\cite{bergou2020stochastic}. In particular, randomized direct-search
methods attain the classical $\mathcal{O}(p\varepsilon^{-2})$
complexity for smooth nonconvex optimization while acting directly on
function comparisons rather than constructing gradient surrogates.
Most of this theory concerns static objectives. More recently,
randomized direct-search was extended to nonconvex time-varying
optimization under inexact bandit feedback
\cite{GR-GB:26-arxiv}, with guarantees depending explicitly on
temporal drift and oracle error.
An online one-point residual direct-search scheme was proposed
heuristically in \cite{GR-GB:26-arxiv}, but its convergence analysis
was left open. The present work provides such an analysis and
establishes stationarity guarantees for this residual direct-search
mechanism.

\subsection{Statement of contributions}
The contributions of this work are threefold. First, we introduce a randomized one-point residual direct-search algorithm for smooth nonconvex time-varying optimization. The algorithm compares each newly observed function value with the preceding observation, allowing it to make a decision after every oracle evaluation without estimating a gradient or tuning a separate descent step size. Second, we establish a non-asymptotic stationarity bound that explicitly captures the effect of temporal drift. The proof uses a Lyapunov-type potential that accounts for the mismatch between the retained iterate and the most recently evaluated point. Under a drift condition tied to the target accuracy \(\varepsilon\), the algorithm attains \(\varepsilon\)-stationarity in \(\mathcal{O}(p\varepsilon^{-2})\) oracle evaluations. Third, we compare the proposed method with two-point direct-search and zeroth-order descent schemes in numerical experiments. The results illustrate how decision frequency and information per decision affect tracking and identify regimes in which the residual rule helps the algorithm reacquire the global basin after a switch.

\subsection{Notation}
We denote by $\mathbb{N}_{\geq0}:=\{0,1,2,\ldots\}$ the set of
nonnegative integers, by $\|\cdot\|$ the Euclidean norm, and by $I_p$
the identity matrix in $\mathbb{R}^{p\times p}$. For an event
$\mathcal{A}$, $\mathds{1}_{\mathcal{A}}$ denotes its indicator
function. Expectations are taken with respect to the algorithmic
randomness unless otherwise stated. A function $f(T)$ is said to be $\mathcal{O}(T^{-\alpha})$ if there exist
constants $c>0$ and $T_0 \ge 0$ such that
$f(T)\le c\,T^{-\alpha},$ 
$\forall\, T\ge T_0.$

\section{Problem formulation}
\label{sec:problem}

We consider the sequence of unconstrained time-varying optimization problems
\begin{equation}
    \min_{u\in\mathbb{R}^p} \ \Phi_t(u),
    \qquad t\in\mathbb{N}_{\geq 0},
    \label{eq:tv_problem}
\end{equation}
where $\Phi_t:\mathbb{R}^p\rightarrow\mathbb{R}$ denotes the (possibly 
nonconvex) objective function at time $t$. Our goal is to generate a sequence 
of decisions that adapts to these evolving objectives. 

We are interested in devising iterative algorithms to solve 
\eqref{eq:tv_problem} that use only function values, without access to
gradients. Moreover, we consider an online information structure in which only 
one function evaluation is available before the objective changes. 
Formally, at each time $t$, the algorithm may 
query a single point $u$ and observe the function value
\begin{equation}
    (t,u)\mapsto \Phi_t(u).
    \label{eq:oracle}
\end{equation}
This restriction models interactions with an evolving environment, where 
evaluating several candidate decisions under the same objective may be 
impractical \cite{zhang2022new}.

To establish these guarantees, we will impose two types of conditions: uniform 
spatial regularity of the objectives and a bound on their variation between 
successive time steps. 

\begin{assumption}[Properties of the objective]
\label{ass:objective}
For every $t\in\mathbb{N}_{\geq 0}$, the function $\Phi_t$ is continuously
differentiable and its gradient is $L$-Lipschitz continuous, i.e.,
\begin{equation*}
    \|\nabla \Phi_t(u)-\nabla \Phi_t(v)\|
    \leq L\|u-v\|,
    \qquad \forall u,v\in\mathbb{R}^p.
\end{equation*}
Moreover, there exists $\Phi_{\rm low}\in\mathbb{R}$ such that
$\Phi_t(u)\geq \Phi_{\rm low},$ for all 
$u\in\mathbb{R}^p,t\in\mathbb{N}_{\geq 0}.$
\end{assumption}

To quantify the temporal mismatch in successive observations, we define the
\textit{one-step drift}
\begin{equation*}
    d_t
    :=
    \sup_{u\in\mathbb{R}^p}
    |\Phi_{t+1}(u)-\Phi_t(u)|,
\end{equation*}
assume $d_t<\infty \ \forall t$, and denote the \textit{cumulative drift} by
\begin{equation}
    D_T:=\sum_{t=0}^{T-1}d_t.
    \label{eq:cumulative_drift}
\end{equation}
This quantity measures the temporal variability against which the method must
adapt its decisions.

Our objective is to develop an optimization method that generates decisions
$\{u_t\}_{t\geq 0}$ using one new evaluation of the oracle~\eqref{eq:oracle}.
Since the method cannot rely on gradient information, we adopt a randomized
approach. Accordingly, we will quantify stationarity through
$\mathbb{E} \left[\|\nabla\Phi_t(u_t)\|\right],$
where the expectation is taken over the algorithm's randomization.
Furthermore, since the function evolves with time, we seek bounds with
explicit dependence on the cumulative temporal drift $D_T$.

\begin{algorithm}[h]
\caption{Online one-point residual direct-search}
\label{alg:one_point_ds_residual}
\begin{algorithmic}[1]

\Require Initial point $u_0=r_0\in\mathbb{R}^p$, probing ratios
$\{\delta_t\}_{t\geq0}$, oracle
$\Phi_t:\mathbb{R}^p\to\mathbb{R}$

\State Evaluate $\Phi_0(u_0)$
\State $t\gets0$

\While{stopping criterion not met}

    \State
    Draw
    $v_t\sim\mathcal{N}(0,\frac{1}{p}I_p)$

    \State
    Set
    \[
        u_{t+1}
        \gets
        r_t+\delta_t v_t
    \]

    \State
    Evaluate
    $\Phi_{t+1}(u_{t+1})$

    \State 
    Update
    \begin{equation}
    r_{t+1}\gets
    \begin{cases}
        u_{t+1},
        & \text{if }
        \Phi_{t+1}(u_{t+1})
        \leq
        \Phi_t(u_t),
        \\[1mm]
        r_t,
        & \text{otherwise}.
    \end{cases}
    \label{eq:update}
    \end{equation}

    \State
    $t\gets t+1$

\EndWhile

\end{algorithmic}
\end{algorithm}

\section{Method description and stationarity guarantees} 
The method proposed to address the stated objectives, named 
\textit{one-point residual direct-search}, is presented in 
\Cref{alg:one_point_ds_residual}.
At each iteration, the method generates a single randomized trial point
around the current reference $r_t$ according to
\begin{equation}
    u_{t+1}
    =
    r_t+\delta_t v_t,
    \label{eq:query_reference}
\end{equation}
evaluates the current objective at this point, and compares the new
observation with the previous oracle value. 
The parameters $\{\delta_t\}_{t\geq0}$ are termed \textit{probing ratios}.
The reference is then updated
according to \eqref{eq:update}. Hence, only one new function evaluation is
required per iteration. It is worth noting that the acceptance test has a 
\textit{residual} structure, in the sense that it compares the new query
with the previously queried point $u_t$, 
rather than with the current reference $r_t$.
Consequently, an accepted query does not necessarily
decrease the objective value at the reference,
even for a static objective
(see 
\Cref{rem:residual_compensation}, shortly below for a discussion).

\begin{remark}[Comparison with other direct-search methods]
This residual acceptance rule creates the main analytical difficulty of
the method. Since the new query is compared with the previous query rather
than with the current reference, the standard descent argument used for
two- or three-point direct-search schemes cannot be applied directly 
\cite{GR-GB:26-arxiv,bergou2020stochastic}. 
\end{remark}

The following result formalizes the non-asymptotic stationarity guarantees of \Cref{alg:one_point_ds_residual}.

\begin{theorem}[Stationarity under temporal drift]
\label{thm:one_point_stationarity}
Suppose that \Cref{ass:objective} holds, and let
$\{(r_t,u_t)\}_{t\geq0}$ be the iterates generated by
\Cref{alg:one_point_ds_residual}. Define
\begin{equation*}
    S_T:=\sum_{t=0}^{T-1}\delta_t,
    \qquad
    Q_T:=\sum_{t=0}^{T-1}\delta_t^2.
\end{equation*}
Then, for every $T\geq1$, it holds that
\begin{equation}
\begin{aligned}
    \min_{1\leq t\leq T}
    \mathbb{E}
    [\|\nabla\Phi_t(u_t)\|]
    \leq\;&
    \frac{\sqrt p}{\kappa S_T}
    \Bigl(
        \Phi_0(u_0)-\Phi_{\rm low}
    \\
    &\quad
        +\frac{L}{2}Q_T
        +\frac{3}{2}D_T
    \Bigr)
    +
    L\frac{Q_T}{S_T},
\end{aligned}
\label{eq:one_point_main_bound}
\end{equation}
where $\kappa=0.14$.
\end{theorem}

\begin{proof}
To account for the mismatch introduced by the residual acceptance rule, we define,
for arbitrary $(r,u)$, 
\[
    \eta_t(r,u)
    :=
    \Phi_t(u)-\Phi_t(r),
\]
so that $\eta_t=\eta_t(r_t,u_t)$,
with $\eta_0=0$ by initialization. This quantity measures the discrepancy
between the objective value at the point queried at time $t$ and the
objective value at the reference retained by the algorithm.

The reference objective $\Phi_t(r_t)$ alone does not fully capture the
effect of the residual acceptance rule: an accepted query may increase
the reference objective while simultaneously resetting the
query--reference mismatch. It is therefore natural to track these two
effects jointly.

We introduce the Lyapunov-type
potential
\begin{equation}
    V_t(r,u)
    :=
    \Phi_t(r)
    +\frac{1}{2}|\eta_t(r,u)|.
    \label{eq:lyapunov}
\end{equation}
For ease of notation, along the trajectory of the algorithm we write
$V_t:=V_t(r_t,u_t)$. The purpose of $V_t$ is not to enforce
monotonicity, but to account jointly for the two quantities affected by
the residual acceptance rule.

For later use, define
\begin{align*}
    \Delta\Phi_t
    &:=
    \Phi_{t+1}(r_t)-\Phi_t(r_t),
    \\
    X_t
    &:=
    \Phi_{t+1}(u_{t+1})
    -
    \Phi_{t+1}(r_t),
    \\
    s_t
    &:=
    \Phi_t(u_t)
    -
    \Phi_{t+1}(r_t).
\end{align*}
By definition of the temporal drift,
\(
    |\Delta\Phi_t|
    \leq
    d_t,
\)
while the acceptance condition is exactly
\(
    X_t\leq s_t.
\)

From the update rule, if $X_t\leq s_t$, the queried point is accepted,
so that $r_{t+1}=u_{t+1}$ and hence $\eta_{t+1}=0$. Otherwise,
$r_{t+1}=r_t$ and $\eta_{t+1}=X_t$. Therefore,
\begin{equation*}
V_{t+1}
=
\begin{cases}
    \Phi_{t+1}(r_t)+X_t,
    &
    X_t\leq s_t,
    \\[1mm]
    \Phi_{t+1}(r_t)+\dfrac{1}{2}|X_t|,
    &
    X_t>s_t.
\end{cases}
\end{equation*}
Equivalently,
\begin{equation*}
    V_{t+1}
    =
    \Phi_{t+1}(r_t)
    +
    X_t\mathds{1}_{\{X_t\leq s_t\}}
    +
    \frac{1}{2}|X_t|
    \mathds{1}_{\{X_t>s_t\}}.
\end{equation*}
On the other hand, since \(
    \eta_t
    =
    s_t+\Delta\Phi_t
\), we have
\[
    V_t
    =
    \Phi_t(r_t)
    +
    \frac{1}{2}|s_t+\Delta\Phi_t|.
\]
Using
\begin{equation*}
    |s_t+\Delta\Phi_t|
    \geq
    |s_t|-|\Delta\Phi_t|,
\end{equation*}
we obtain
\begin{equation*}
\begin{aligned}
    V_{t+1}-V_t
    \leq\;&
    \Delta\Phi_t
    +\frac{1}{2}|\Delta\Phi_t|
    \\
    &+
    X_t\mathds{1}_{\{X_t\leq s_t\}}
    +
    \frac{1}{2}|X_t|
    \mathds{1}_{\{X_t>s_t\}}
    -
    \frac{1}{2}|s_t|.
\end{aligned}
\end{equation*}
This inequality holds pathwise, i.e., for every realization of the algorithmic randomness.
Since $|\Delta\Phi_t|\leq d_t$,
\begin{equation*}
    \Delta\Phi_t
    +\frac{1}{2}|\Delta\Phi_t|
    \leq
    \frac{3}{2}d_t.
\end{equation*}
The remaining terms depend only on the randomized objective variation
$X_t$ and on the acceptance threshold $s_t$.
It is therefore convenient to collect the two outcomes of the
accept--reject rule into the progress function
\begin{equation}
    H(x,s)
    :=
    x\mathds{1}_{\{x\leq s\}}
    +
    \frac{1}{2}|x|\mathds{1}_{\{x>s\}}
    -
    \frac{1}{2}|s|.
    \label{eq:H_definition}
\end{equation}
With this notation, $H(X_t,s_t)$ collects the contribution of the
randomized query and the accept--reject decision to the one-step
variation of the potential. 

We obtain
\begin{equation}
    V_{t+1}-V_t
    \leq
    \frac{3}{2}d_t
    +
    H(X_t,s_t).
    \label{eq:lyapunov_recursion}
\end{equation}
This pathwise recursion does not imply that $V_t$ decreases. Its
usefulness is that, after taking conditional expectation,
\Cref{lem:residual_descent} turns the term $H(X_t,s_t)$ into a negative
gradient contribution plus a controlled probing error.

Let $\mathcal{F}_t$ denote the information available before drawing
$v_t$. Conditionally on $\mathcal{F}_t$, $r_t$ and $s_t$ are fixed,
whereas
\[
    v_t
    \sim
    \mathcal{N}
    \left(
        0,\frac{1}{p}I_p
    \right)
\]
is independent of $\mathcal{F}_t$. Since
$u_{t+1}=r_t+\delta_t v_t$, the residual-descent result established in
\Cref{lem:residual_descent}, applied to $f=\Phi_{t+1}$, gives
\begin{equation*}
    \mathbb{E}
    [H(X_t,s_t)\mid\mathcal{F}_t]
    \leq
    -
    \kappa
    \frac{\delta_t}{\sqrt p}
    \|\nabla\Phi_{t+1}(r_t)\|
    +
    \frac{L}{2}\delta_t^2.
\end{equation*}
Combining this inequality with~\eqref{eq:lyapunov_recursion} yields
\begin{equation}
\begin{aligned}
    \mathbb{E}
    [V_{t+1}\mid\mathcal{F}_t]
    \leq V_t
    &-
    \kappa
    \frac{\delta_t}{\sqrt p}
    \|\nabla\Phi_{t+1}(r_t)\|
    \\
    &+
    \frac{L}{2}\delta_t^2
    +
    \frac{3}{2}d_t.
\end{aligned}
\label{eq:conditional_drift}
\end{equation}

Taking expectations and summing over $t=0,\ldots,T-1$, together with
$V_0=\Phi_0(u_0)$ and $V_T\geq\Phi_{\rm low}$, gives
\begin{equation}
\begin{aligned}
    \frac{\kappa}{\sqrt p}
    \sum_{t=0}^{T-1}
    \delta_t
    \mathbb{E}
    [\|\nabla\Phi_{t+1}(r_t)\|]
    \leq\;&
    \Phi_0(u_0)-\Phi_{\rm low}
    \\
    &+
    \frac{L}{2}Q_T
    +
    \frac{3}{2}D_T.
\end{aligned}
\label{eq:reference_stationarity}
\end{equation}

Finally, by $L$-smoothness and~\eqref{eq:query_reference},
\begin{equation*}
    \|\nabla\Phi_{t+1}(u_{t+1})\|
    \leq
    \|\nabla\Phi_{t+1}(r_t)\|
    +
    L\delta_t\|v_t\|.
\end{equation*}
Since $\mathbb{E}\|v_t\|\leq1$, multiplying by $\delta_t$,
summing, and applying~\eqref{eq:reference_stationarity} gives
\begin{equation*}
\begin{aligned}
    \sum_{t=0}^{T-1}
    \delta_t
    \mathbb{E}
    [\|\nabla\Phi_{t+1}(u_{t+1})\|]
    \leq\;&
    \frac{\sqrt p}{\kappa}
    \Bigl(
        \Phi_0(u_0)-\Phi_{\rm low}
    \\
    &\quad
        +\frac{L}{2}Q_T
        +\frac{3}{2}D_T
    \Bigr)
    +
    LQ_T.
\end{aligned}
\end{equation*}
Weighted averaging and setting $k=t+1$ prove
\eqref{eq:one_point_main_bound}.
\end{proof}

\Cref{thm:one_point_stationarity} bounds the smallest expected gradient norm 
attained over the first $T$ iterations. 
Interestingly, the bound separates the contributions of 
the initial objective gap, the random probing, and the cumulative temporal 
drift, thereby quantifying how changes in the objective affect the attainable 
stationarity accuracy.



\begin{remark}[Objective increases and residual compensation]
\label{rem:residual_compensation}
Since each new evaluation is compared with the preceding query rather
than with the current reference, acceptance does not necessarily imply
a decrease of the objective at the reference, even for a static
objective. Acceptance does, however, reset the query--reference
residual, since $r_{t+1}=u_{t+1}$ implies $\eta_{t+1}=0$.

The role of the potential $V_t$ is to account jointly for objective and residual variations
so that their one-step evolution satisfies the controlled drift
relation~\eqref{eq:conditional_drift}. This inequality has the standard descent-plus-error structure: whenever the gradient term dominates the probing and temporal-drift terms, the potential decreases in expectation. When the gradient norm becomes small, this dominance may be lost and monotonicity of \(V_t\) is no longer guaranteed. This mirrors the two-point direct-search analysis \cite{GR-GB:26-arxiv}, with the main difference that the residual method requires the augmented potential \(V_t\) in place of the objective value itself. 
\end{remark}


\begin{corollary}[Iteration complexity under constant probing ratio]
\label{cor:constant_probing}
Suppose that the assumptions of \Cref{thm:one_point_stationarity} hold.
Fix $\varepsilon>0$, define $C_p:=L(1+\frac{\sqrt p}{2\kappa})$, and set
$\delta_t\equiv\delta:=\frac{\varepsilon}{3C_p}.$
Let $T\in\mathbb{N}_{\geq1}$ and suppose that
\begin{equation}\label{eq:temporal-drift_condition}
    \frac{D_T}{T}
    \leq\frac{2\kappa\varepsilon^2}{27C_p\sqrt p}.
\end{equation}
Then, for any such $T$ satisfying
\begin{equation}
    T\geq\frac{9C_p\sqrt p}{\kappa\varepsilon^2}
    \bigl(\Phi_0(u_0)-\Phi_{\rm low}\bigr),
    \label{eq:constant_T_condition}
\end{equation}
the iterates of \Cref{alg:one_point_ds_residual} satisfy
\begin{equation*}
    \min_{1\leq t\leq T}
    \mathbb{E}[\|\nabla\Phi_t(u_t)\|]\leq\varepsilon.
\end{equation*}
Consequently, provided that \eqref{eq:temporal-drift_condition} holds, 
$\mathcal{O}(p\varepsilon^{-2})$ oracle evaluations suffice to attain
the prescribed accuracy.
\end{corollary}

\begin{proof}
Applying \Cref{thm:one_point_stationarity} with $\delta_t\equiv\delta$ yields
\begin{equation}
\begin{aligned}
    \min_{1\leq t\leq T}
    \mathbb{E}
    [\|\nabla\Phi_t(u_t)\|]
    \leq\;&
    \frac{\sqrt p}
    {\kappa T\delta}
    \bigl(
        \Phi_0(u_0)-\Phi_{\rm low}
    \bigr)
    \\
    &+
    C_p\delta
    +
    \frac{3\sqrt p}{2\kappa}
    \frac{D_T}{T\delta},
\end{aligned}
\label{eq:constant_probe_bound}
\end{equation}
Then the probing contribution in
\eqref{eq:constant_probe_bound} satisfies
\begin{equation}
    C_p\delta=\varepsilon/3.
\end{equation}

Moreover, if the average temporal drift satisfies
\begin{equation*}
    \frac{D_T}{T}
    \leq
    \frac{2\kappa}
    {27C_p\sqrt p}
    \varepsilon^2,
\end{equation*}
then
\begin{equation*}
    \frac{3\sqrt p}{2\kappa}
    \frac{D_T}{T\delta}
    \leq
    \frac{\varepsilon}{3}.
\end{equation*}
Finally, the initial-gap contribution is also upper bounded by
$\varepsilon/3$ whenever \eqref{eq:constant_T_condition} is satisfied. 

Combining the three bounds yields
\begin{equation*}
    \min_{1\leq t\leq T}
    \mathbb{E}
    [\|\nabla\Phi_t(u_t)\|]
    \leq
    \varepsilon.
\end{equation*}

Finally, since
\begin{equation*}
    C_p
    =
    L\left(
        1+\frac{\sqrt p}{2\kappa}
    \right)
    =
    \mathcal{O}(\sqrt p),
\end{equation*}
choosing $T$ as the ceiling of the threshold in
\eqref{eq:constant_T_condition}, with $T\geq1$, gives a sufficient horizon
of order $\mathcal{O}(p\varepsilon^{-2})$, provided that the temporal-drift condition \eqref{eq:temporal-drift_condition}
holds at that horizon. Here, $L$ and the initial objective gap are treated
as fixed.
\end{proof}

The corollary shows that the algorithm attains an $\varepsilon$-stationary
point in expectation within the iteration budget \eqref{eq:constant_T_condition}, 
provided that $D_T$ satisfies \eqref{eq:temporal-drift_condition}.
It is worth noting that \eqref{eq:temporal-drift_condition} requires the target 
accuracy to satisfy $\varepsilon\geq \sqrt{\frac{27C_p\sqrt p}{2\kappa}\frac{D_T}{T}}$;
this threshold scales as $\sqrt{pD_T/T}$, making explicit how the average 
temporal drift and the dimension restrict the certifiable accuracy.

\begin{remark}[Oracle complexity]
\Cref{cor:constant_probing} shows that the method retains the classical 
$\mathcal{O}(p\varepsilon^{-2})$ oracle complexity \cite{GR-GB:26-arxiv,bergou2020stochastic,mehrnoosh2025two}, despite using only one function evaluation per iteration.
\end{remark}

\section{Simulation results}

In this section, we investigate three complementary properties of the
method: tracking of a moving optimizer, escape from an inferior local
minimum, and reacquisition of a changing global basin.

\begin{figure}[t!]
    \centering
    \includegraphics[width=  0.9\columnwidth]{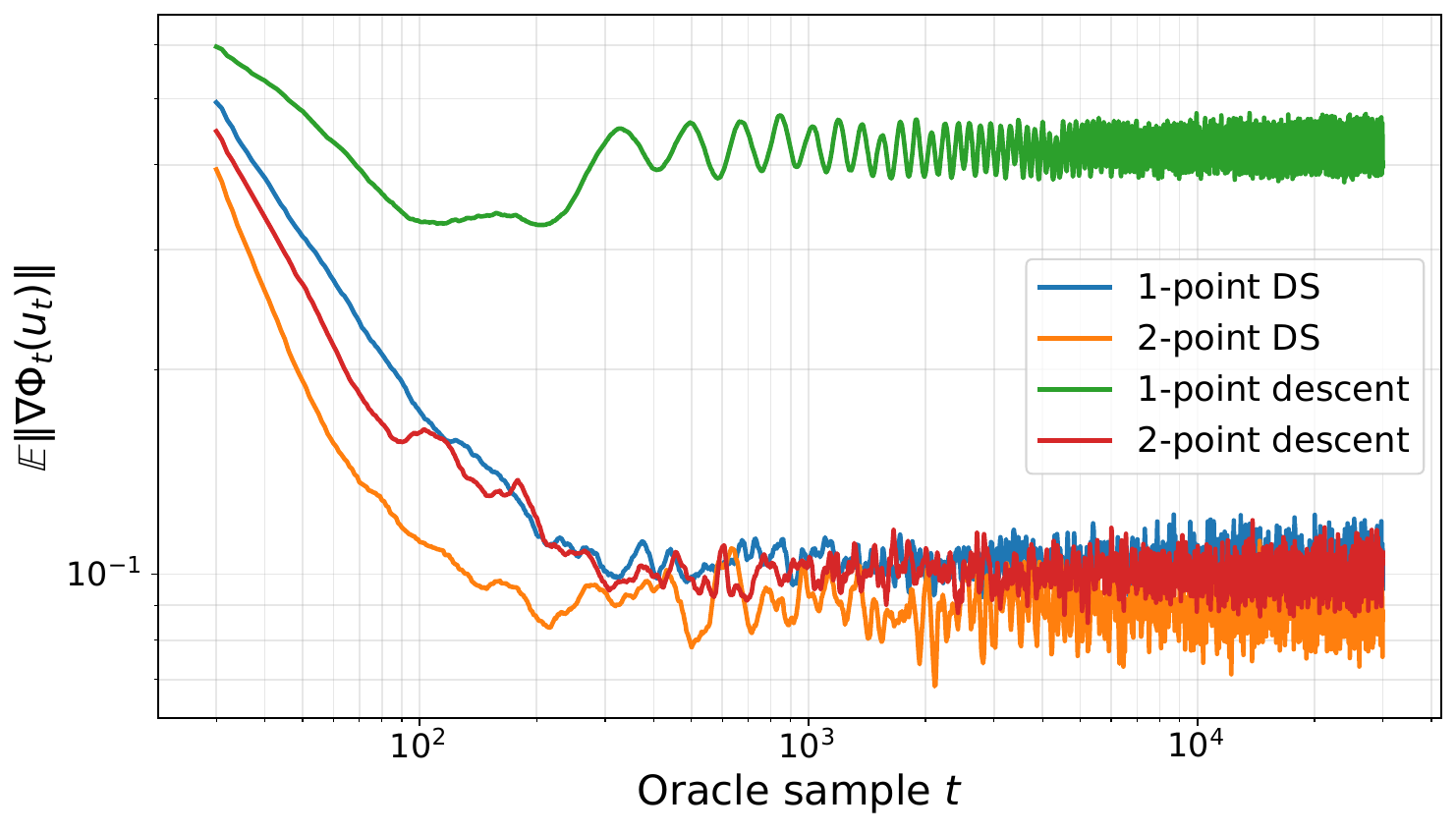}
    \caption{
Monte-Carlo averaged expected stationarity measure as a function of the oracle sample index for the one-point and two-point direct-search methods and the corresponding one-point and two-point descent-based schemes. The temporal variation period is fixed to $P=700$. Curves are smoothed using a moving average (window length = 30) for visualization. \textit{DS} notation means \textit{direct-search}.}
    \label{fig:gd}
\end{figure}

\subsection{Comparison with other zeroth-order methods}
\label{sec:comparison_others}
We consider the two-dimensional objective
\begin{align*}    \Phi_t(u)=\tfrac12\|u\|^2-b_t^\top\tanh(u),
    && b_{t,i}=m_{t,i}\cosh^2(m_{t,i}),
\end{align*}
where the nonlinearities act componentwise and
\begin{equation*}   m_t=\tfrac12\begin{bmatrix}\cos\theta_t\\ \sin\theta_t\end{bmatrix},
    \qquad \theta_t=2\pi t/P+\varphi.
\end{equation*}
Here, $P$ is a parameter used to model the period of the temporal variation. 
Observe that the objective is strongly convex and satisfies $\nabla\Phi_t(m_t)=0$;
therefore, the optimizer is given by $u_t^\star=m_t$. 
Throughout this section, all methods are initialized at $r_0=0$; simulation results are 
Monte-Carlo averaged over $20$ independent  realizations of the algorithm.

\Cref{fig:gd} compares the averaged stationarity measure $\mathbb{E}\|\nabla \Phi_t(u_t)\|$ as a function of the oracle sample index for four methods: our one-point direct-search (\Cref{alg:one_point_ds_residual}), the two-point method\footnote{Although a comparison would be possible, for clarity, we have chosen not to compare those methods with the three-point direct-search method \cite{bergou2020stochastic}. We have, in fact, observed numerically that this method behaves in a manner quite similar to the two-point method.
} 
\cite{GR-GB:26-arxiv},  
and the corresponding descent-based schemes
\cite{shames2019online,zhang2024boosting}: 
\[
\begin{aligned}
&
\left\{
\begin{aligned}
\widehat g_{t+1}^{\mathrm{1pt}}
&=
\frac{p}{\delta_t}
\left[
\Phi_{t+1}\!\left(r_t+\delta_t v_t\right)
-
\Phi_t\!\left(r_{t-1}+\delta_{t-1}v_{t-1}\right)
\right]v_t,
\\
r_{t+1}
&=
r_t-\eta_{\mathrm{1pt}}
\widehat g_{t+1}^{\mathrm{1pt}} .
\end{aligned}
\right.
\\[3mm]
&
\left\{
\begin{aligned}
\widehat g_{t+1}^{\mathrm{2pt}}
&=
\frac{p}{\delta_t}
\left[
\Phi_{t+1}\!\left(r_t+\delta_t v_t\right)
-
\Phi_t(r_t)
\right]v_t,
\\
r_{t+2}
&=
r_t-\eta_{\mathrm{2pt}}
\widehat g_{t+1}^{\mathrm{2pt}} .
\end{aligned}
\right.
\end{aligned}
\]

For this figure, we used
\(
\delta_t = \max\left(1/\sqrt{1+t},\delta_{\min}\right)
\) for all methods.
It implies that the method starts with relatively large probing steps when it is far from the optimum and then progressively decreases them. The lower bound $\delta_{\min}$ -- selected as $\delta_{\min}=0.05$ after fine-tuning -- prevents the probing radius from becoming too small, in order to be still able to track the moving minimum. 


\Cref{fig:gd} shows that the two direct-search methods and the
two-point descent-based scheme approach comparable late-time
stationarity levels, whereas the one-point descent-based method settles
at a noticeably higher tracking floor. This late-time
stationarity level is consistent with the term \(
    L(
        \frac{\sqrt p}{2\kappa}+1
    )\frac{Q_T}{S_T}
    +
    \frac{3\sqrt p}{2\kappa}\frac{D_T}{S_T}
\) in the upper bound \eqref{eq:one_point_main_bound}. Indeed, as $T$ increases, the other terms of \eqref{eq:one_point_main_bound} tend to zero. The bound is not intended, however, to predict the numerical value of
the observed plateau.

\begin{remark}[Descent-based step size]
\label{step}    

The descent-based schemes
additionally require the selection of a step size $\eta$; the values
used here were selected independently on a separate Monte-Carlo
validation set and then kept fixed. For the one-point descent method,
the validation-optimal step size lies close to the stability boundary:
slightly larger values lead to divergence, whereas smaller values
result in slower adaptation. This illustrates the sensitivity of the gradient-surrogate scheme to the additional step size parameter.
\end{remark}

\begin{figure}[H]
    \centering
    \includegraphics[width=  0.9\columnwidth]{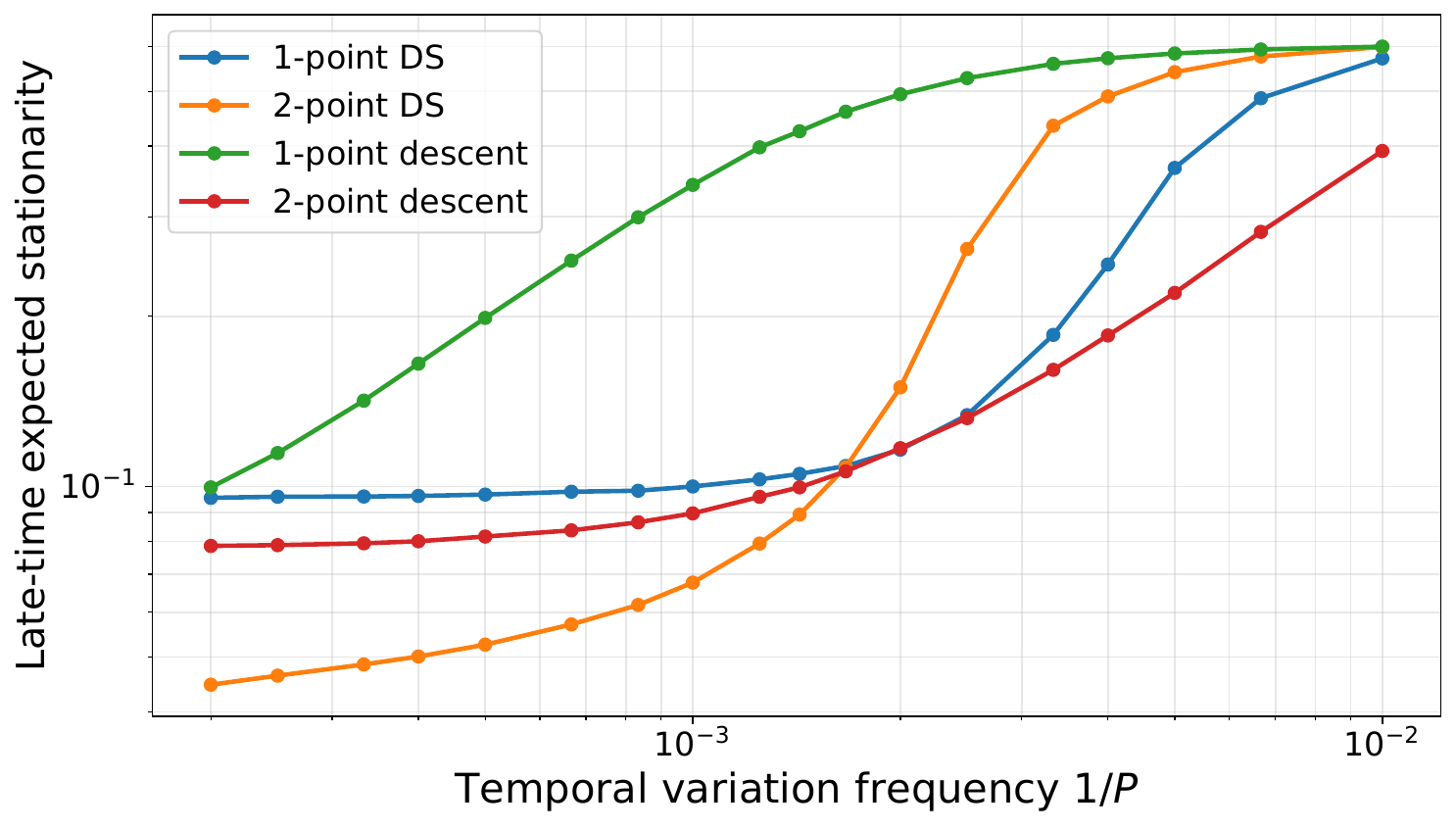}
    \caption{
Late-time expected stationarity measure $\mathbb{E}\|\nabla\Phi_t(u_t)\|$ of the one-point and two-point direct-search and the corresponding one-point and two-point descent-based methods as a function of the temporal variation frequency $1/P$. The step size $\eta$ has been tuned independently using a separate set of Monte Carlo simulations
and is then kept constant throughout the frequency sweep.
}
    \label{fig:frequency}
\end{figure}

\Cref{fig:frequency} shows a clear crossover between the two
direct-search schemes: the two-point method achieves lower stationarity
values at low temporal frequencies, whereas the one-point residual
method becomes preferable at higher frequencies. This is not surprising: at small 
frequencies, the two-point method
performs better because its acceptance decision is anchored to the
current reference using an additional function evaluation, while the
objective changes little during this additional sampling. On the other hand, at high frequencies, the increased decision rate of the one-point residual
method becomes more valuable, since reusing the previous observation
allows a new decision after every oracle evaluation.
Finally, the two-point descent-based method \cite{shames2019online} shows a behavior similar to 
the one-point direct-search method, but still requires tuning the step size $\eta$ (see 
\Cref{step}). 

\begin{table}[H]
    \centering
    \caption{
    Empirical guideline for method selection.
    }
    \label{tab:method-selection-map}

    \small
    \setlength{\tabcolsep}{3pt}
    \renewcommand{\arraystretch}{1.1}

    \begin{tabular}{c| c c}
        \toprule
        Frequency&
        $F \ll F_{\mathrm{tr}}$
        &
        $F \gg F_{\mathrm{tr}}$
        \\
        \midrule

        $\text{Method}$
        &
        \textbf{2-point}
        &
        \textbf{1-point}
        \\

        \bottomrule
    \end{tabular}
\end{table}

\Cref{tab:method-selection-map} summarizes the empirical trade-off: the two-point method is preferable for slowly varying objectives, whereas the one-point method becomes advantageous at higher temporal frequencies. Here, $F=1/P$, and for this example the crossover occurs around $F_{\rm tr}\simeq1.4\times10^{-3}$ ($P_{\rm tr}\simeq700$). This threshold is problem-dependent and should be considered merely as a qualitative guideline. At sufficiently high frequencies, all methods eventually lose tracking accuracy.

\subsection{Escape from a local minimum}
\label{sec:well_experiment}

\begin{figure}[H]
    \centering
    \includegraphics[width=\columnwidth]{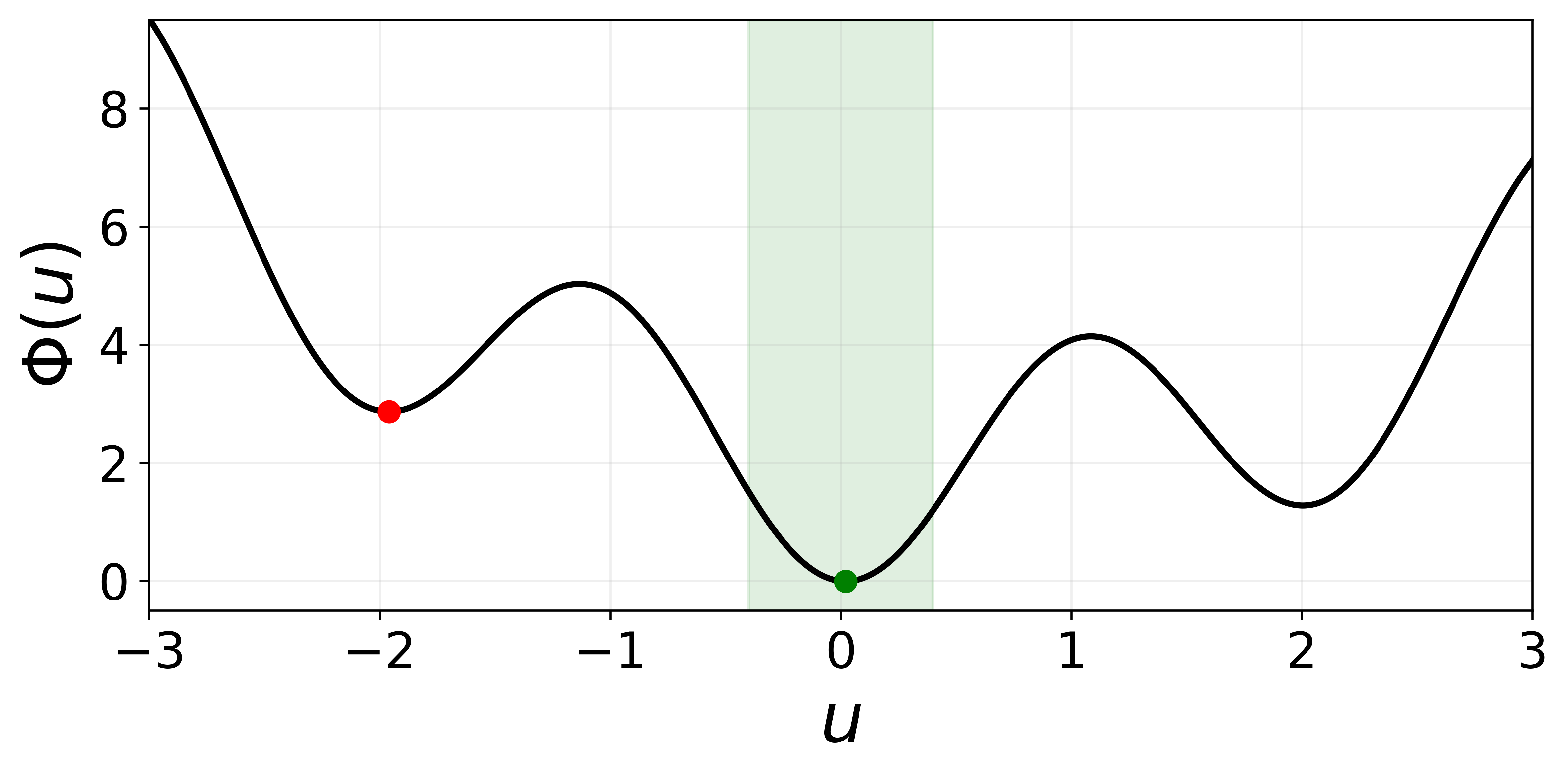}
    \caption{Escape from an inferior local minimum: objective landscape \eqref{eq:multiwell_cost}, initial
    point (red), and global minimizer (green). }
    \label{fig:multiwell}
\end{figure}

In this section, we illustrate the ability of the residual one-point direct-search method to escape from a local minimum in a static nonconvex setting.
To isolate this exploration mechanism from the tracking properties
studied above, we consider the following static nonconvex objective:
\begin{equation}
    \Phi(u)
    =
    \frac{1}{2}u^2
    +2\bigl(1-\cos(3u)\bigr)
    -0.4u.
    \label{eq:multiwell_cost}
\end{equation}
The objective has several local minima, as shown in \Cref{fig:multiwell}. All methods are initialized at the
left-hand local minimum, $u_0\simeq-1.96$, where
$\Phi(u_0)\simeq2.87$, whereas the global minimum is located near
$u^\star\simeq0.02$, with $\Phi(u^\star)\simeq-0.004$.

\begin{figure}[h]
    \centering
    \includegraphics[width=\columnwidth]{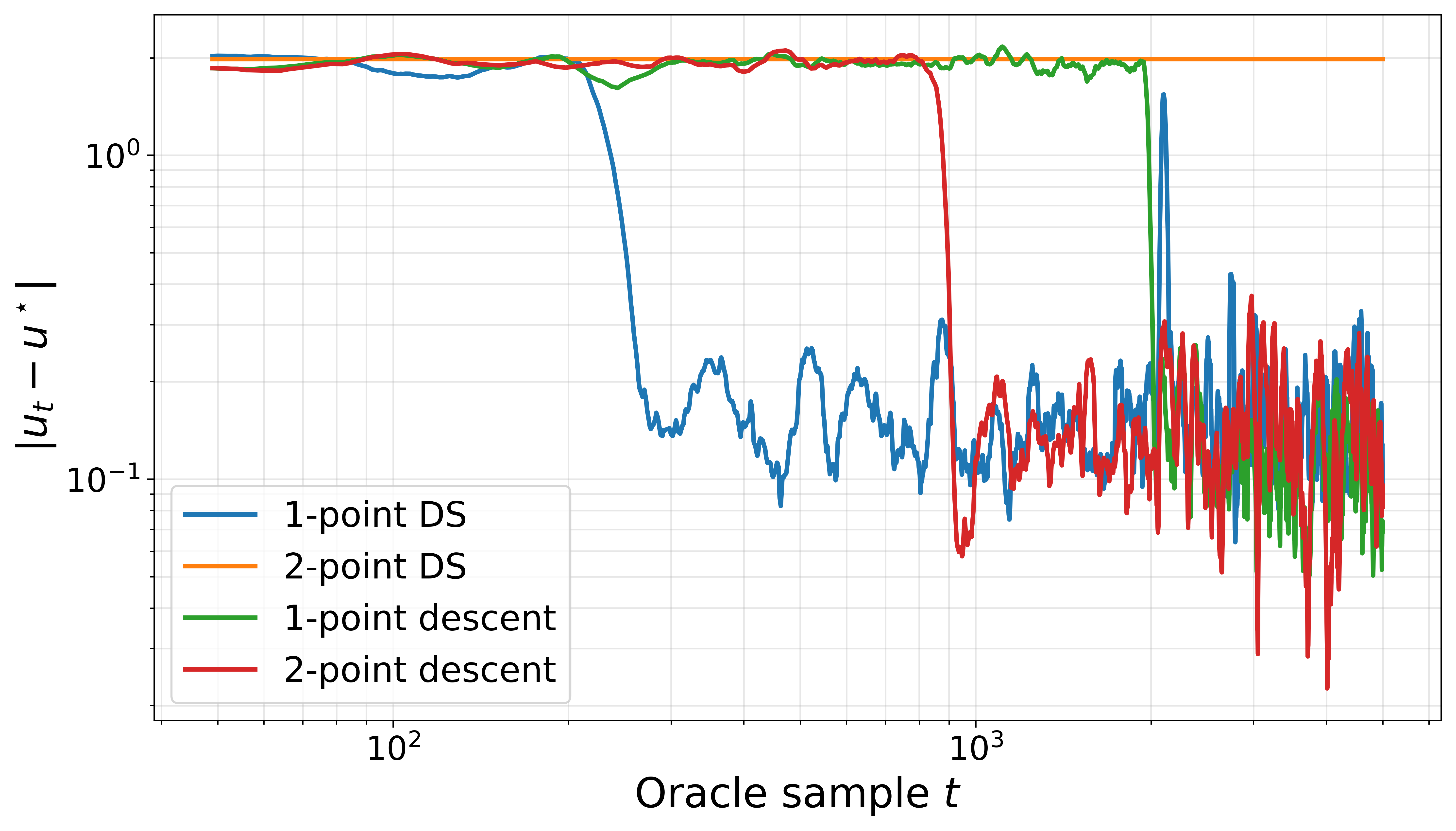}
    \caption{Evolution of the metric $|u_t-u^*|$ for $\delta=0.3$. We set by fine-tuning $\eta_{1pt}=0.013$ and $\eta_{2pt}=0.014.$
    }
    \label{fig:multiwell_conv}
\end{figure}

\Cref{fig:multiwell_conv} 
reports results between the different methods for a single run with $\delta = 0.3$.
The residual one-point and the descent-based methods reach a neighborhood of the global minimum -- corresponding to the oscillations around $10^{-1}$ -- whereas the two-point direct-search method is statistically unable to escape the local minimum.\footnote{Escape remains possible for both two-point schemes because the Gaussian probes are unbounded, but through different mechanisms. Two-point direct-search essentially requires a single probe large enough to reach a better basin directly, which is extremely unlikely for $\delta=0.3$. In contrast, two-point descent can escape through a sequence of more moderate nonlocal probes: for instance, a sufficiently large negative $v_t$ can probe far to the left, where the objective is higher, producing a large update to the right; a subsequent positive probe can then sample beyond the barrier and produce another rightward update. Such events require much smaller $\|v_t\|$ and are therefore considerably more likely than the direct jump required by two-point direct-search.}

This behavior is explained by the non-monotone acceptance mechanism.
Unlike the two-point direct-search schemes, the residual one-point direct-search method can accept a
query whose objective value exceeds that at the current reference, provided
that it improves on the preceding observation. Such accepted uphill moves
can facilitate traversal of the barrier separating the two wells. The same
mechanism may subsequently move the reference away from the global well;
thus, the experiment illustrates enhanced exploration rather than uniform
improvement in final objective value.

\begin{figure}[h]
    \centering
    \includegraphics[width=\columnwidth]{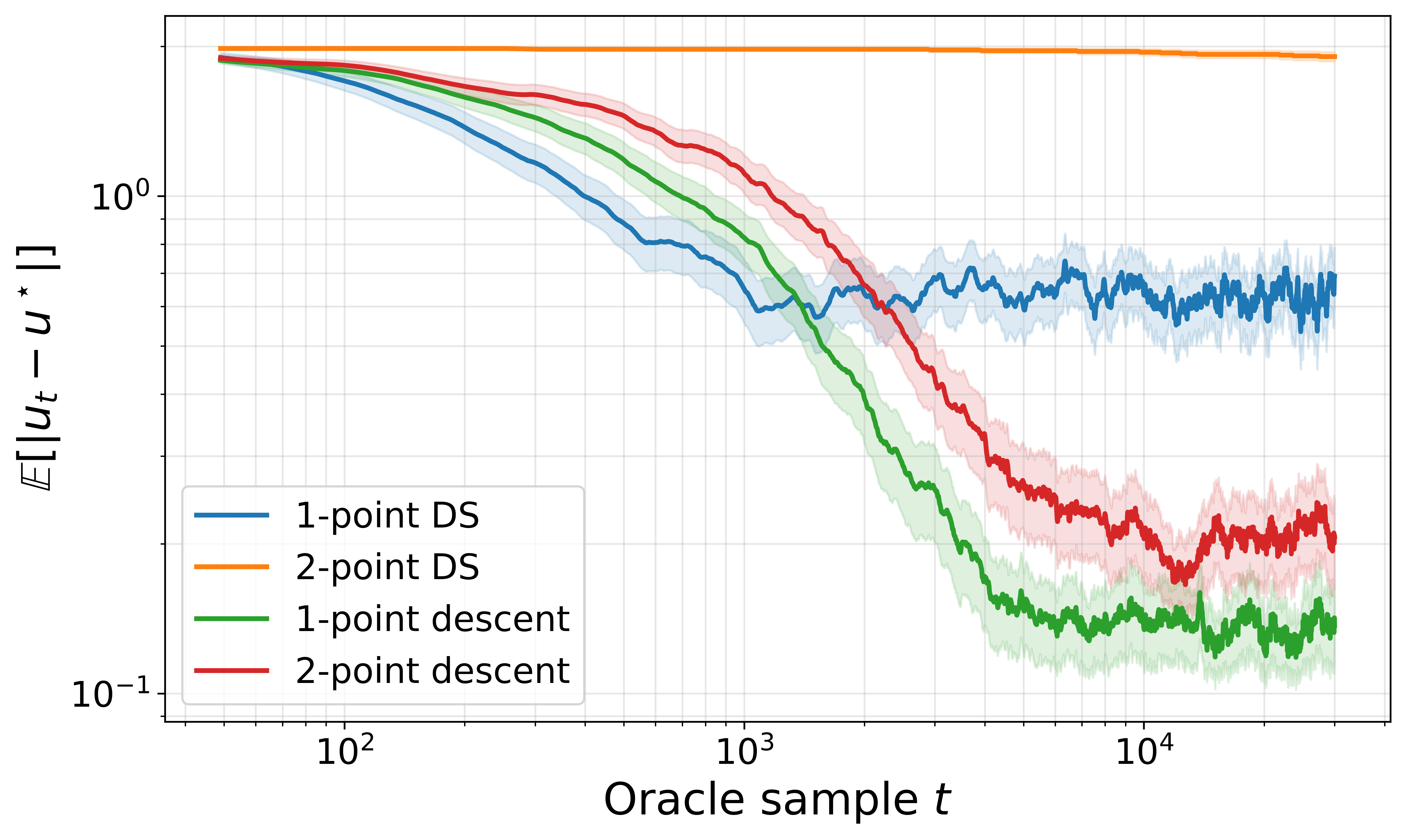}
    \caption{Evolution of the metric $\mathbb{E}|u_t-u^*|$ for $\delta=0.3$, average over $300$ runs (varying the $v_t$ sequence). Shaded regions show approximate $95\%$ confidence intervals.}
    \label{fig:multiwell_CI}
\end{figure}

\Cref{fig:multiwell_CI} reports the results averaged over 300 independent
realizations of the random search directions $\{v_t\}$ to assess whether
the behavior observed in a single run persists across realizations.
The one-point method exhibits
a higher late-time average distance to the global minimizer than the
descent-based methods, , mainly because its greater volatility induces a higher probability of moving back toward a local minimum before eventually returning to the global one. These rare but costly excursions significantly increase the average. The descent-based methods can also exhibit this behavior, but less frequently. For smaller probing ratios, we expect the descent-based methods to escape less frequently, as their finite-difference probes become increasingly local. This may create a regime in which the one-point direct-search method becomes comparatively more effective. Note that these experiments illustrate the exploration mechanism and do not imply global-convergence guarantees.

\subsection{Time-varying nonconvex function}

In this section, we study the basin switching in a time-varying nonconvex setting (thus 
combining the properties investigated in \Cref{sec:comparison_others} and 
\Cref{sec:well_experiment}). To this end, we consider
\[
\Phi_t(u)
=
\frac{1}{2}u^2
+
2\bigl(1-\cos(3u)\bigr)
-
0.4u
-
\beta_t\tanh(u),
\]
with
\(
\beta_t
=
B\sin\!\left(\frac{2\pi t}{P}\right).
\)
The periodic perturbation preserves the multi-well structure and makes
the relative depths of the wells vary. For a sufficiently large value of $B$, the identity
of the global minimizer changes periodically, forcing the
algorithms to locate the new global basin repeatedly.

A \textit{global-well switch}
occurs when two wells exchange their ordering, so that the global
minimizer moves from one local basin to another. Although
$\Phi_t$ varies smoothly in time, the identity of the basin containing
the global minimizer therefore changes at discrete switching times
$t_s$.

For each switch time $t_s$, define the corresponding
\textit{reacquisition interval}
\[
    I_s := [t_s,t_{s+1}),
\]
where $t_{s+1}$ is the subsequent global-well switch. We then define the
successful-reacquisition event
\[
\mathcal{E}_s
:=
\left\{
\exists\, t\in I_s :
|u_t-u_t^\star|<r_{\rm basin}
\right\}.
\]
where $r_{\rm basin}>0$
defines the neighborhood associated with the current global basin.
We define the average reacquisition probability as
\[
P_{\rm reacq}
:=
\frac{1}{N_{\rm sw}}
\sum_{s=1}^{N_{\rm sw}}
\mathbb{P}(\mathcal{E}_s)
\]
where $N_{\rm sw}$ denotes the total number of global-well switches
observed over the considered time horizon.
It measures the average probability of entering the new global basin
before the subsequent switch. In the simulations,
$P_{\rm reacq}$ is estimated by Monte-Carlo averaging over independent
realizations of the probing directions.
\begin{figure}[h]
    \centering
    \includegraphics[width=\columnwidth]{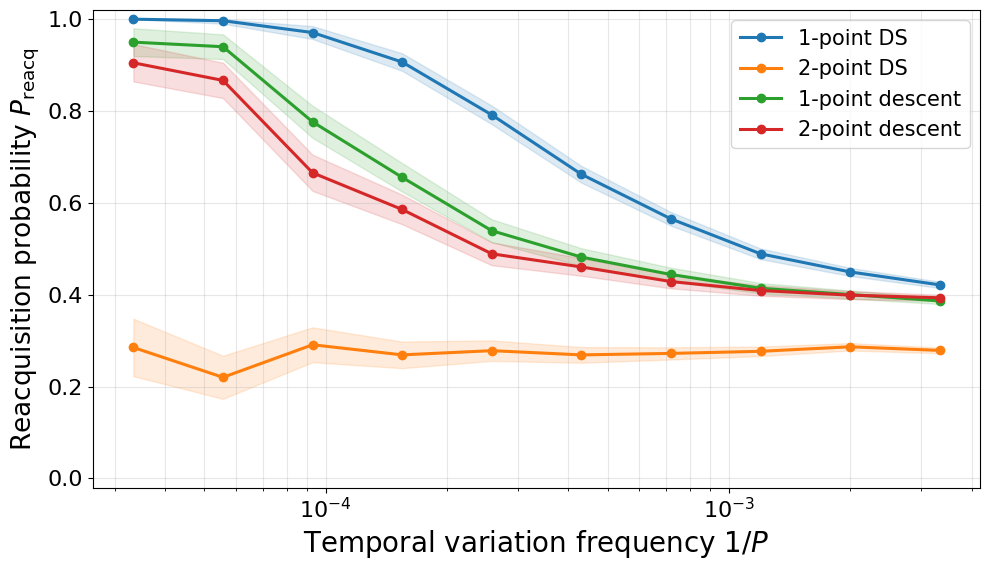}
    \caption{Reacquisition probability of the current global basin as a function of the temporal variation frequency \(1/P\). We set $B=3.5$, $r_{\rm basin}=0.75$, and
$\delta=0.3$. The descent-based step sizes are fixed to the values
selected by independent fine-tuning, $\eta_{\rm 1pt}=0.0133$ and
$\eta_{\rm 2pt}=0.0144$. The results are averaged over $50$
independent realizations of the probing directions. Curves report Monte-Carlo averages, and shaded regions show approximate \(95\%\) confidence intervals.}
    \label{fig:tv_nonconv}
\end{figure}

\Cref{fig:tv_nonconv} shows that, at low temporal frequencies, the residual
one-point direct-search almost invariably reacquires the new global basin and outperforms both descent-based schemes, while the two-point direct-search only rarely reacquires the new basin due to its monotonic mechanism. As the frequency increases, the time available between two basin changes decreases and \(P_{\rm reacq}\) decreases for all methods capable of changing basins; their performance eventually becomes comparable. This shows that residual non-monotonicity favors the exploration and reacquisition of basins in evolving nonconvex landscapes, but that this advantage disappears when the landscape changes too rapidly.

\section{Conclusions}

This work establishes stationarity guarantees for one-point residual
direct-search in smooth nonconvex time-varying optimization. A
residual Lyapunov-type construction yields a non-asymptotic bound under
temporal drift while retaining the
$\mathcal{O}(p\varepsilon^{-2})$ oracle-complexity scaling. The main
takeaway from the numerical study is a trade-off between information
per decision and decision frequency: two-point direct-search is preferable
for slowly varying objectives, whereas residual one-point direct-search can
be advantageous when faster adaptation and exploration are required.
In nonconvex evolving landscapes, this increased exploration also
facilitates reacquisition after global-well switches, at the price of
greater volatility. Extending the framework to constrained problems
and adaptive probing strategies constitutes a natural direction for
future work.

\section{Appendix}
In this section, we present an instrumental result used in the proof of 
\Cref{thm:one_point_stationarity}.
\label{proof_lemma_1}
\begin{lemma}[Residual descent]
\label{lem:residual_descent}
Let $f:\mathbb{R}^p\rightarrow\mathbb{R}$ have an
$L$-Lipschitz continuous gradient, let
$r\in\mathbb{R}^p$, $\delta>0$, $s\in\mathbb{R}$, and
$v\sim\mathcal{N}(0,\frac{1}{p}I_p)$. Let $H(X,s)$ be defined as in \eqref{eq:H_definition}. Define
\(
    X:=f(r+\delta v)-f(r).
\)

Then
\begin{equation}
    \mathbb{E}[H(X,s)]
    \leq
    -\kappa\frac{\delta}{\sqrt{p}}
    \|\nabla f(r)\|
    +\frac{L}{2}\delta^2,
    \label{eq:H_bound}
\end{equation}
where one may take $\kappa=0.14$.
\end{lemma}
\begin{proof}
Let
\(
    A
    :=
    \delta\langle\nabla f(r),v\rangle.
\)
By $L$-smoothness,
\begin{equation}
    X=A+\rho,
    \qquad
    |\rho|
    \leq
    \frac{L}{2}\delta^2\|v\|^2.
    \label{eq:taylor_remainder}
\end{equation}
Since
$v\sim\mathcal{N}(0,\frac{1}{p}I_p)$,
the scalar product
$\langle\nabla f(r),v\rangle$
is Gaussian with zero mean and variance
\begin{equation*}
    \operatorname{Var}
    \bigl(
        \langle\nabla f(r),v\rangle
    \bigr)
    =
    \nabla f(r)^\top
    \left(
        \frac{1}{p}I_p
    \right)
    \nabla f(r)
    =
    \frac{1}{p}
    \|\nabla f(r)\|^2.
\end{equation*}
Therefore,
\(
    A
    =
    \delta
    \langle\nabla f(r),v\rangle
    \sim
    \mathcal{N}(0,\sigma^2),
\)
with
\begin{equation*}
    \sigma
    =
    \frac{\delta}{\sqrt p}
    \|\nabla f(r)\|.
\end{equation*}

For $s\geq0$, define
\begin{equation}
    \psi_s^+(x)
    :=
    x-\frac{1}{2}(x-s)_+-\frac{s}{2},
\end{equation}
and, for $s<0$,
\begin{equation}
    \psi_s^-(x)
    :=
    \frac{s}{2}
    +\frac{1}{2}|x|
    -\frac{3}{2}(s-x)_+.
\end{equation}
In the corresponding cases,
$H(x,s)\leq\psi_s^\pm(x)$, and $\psi_s^\pm$ is $1$-Lipschitz.
Therefore,
\begin{equation}
    H(X,s)
    \leq
    \psi_s^\pm(A)+|X-A|.
    \label{eq:H_psi}
\end{equation}

Let $\varphi$ and $\Psi$ denote the density and cumulative distribution
function of a standard Gaussian random variable. 


If $\sigma=0$, then $\nabla f(r)=0$ and $A=0$ almost surely.
Moreover, $\psi_s^\pm(0)\leq 0$, and therefore, using \eqref{eq:taylor_remainder} and \eqref{eq:H_psi},
\[
\mathbb{E}[H(X,s)]
\leq
\mathbb{E}|X-A|
\leq
\frac{L}{2}\delta^2,
\]
which proves the claim in this case.

Assume now that $\sigma>0$. Let
\(
    z:=s/\sigma.
\) 

If $s\geq0$,
since $\mathbb{E}[A]=0$,
\begin{equation*}
    \mathbb{E}[\psi_s^+(A)]
    =
    -\frac{1}{2}
    \mathbb{E}[(A-s)_+]
    -\frac{s}{2}.
\end{equation*}
Writing
$A=\sigma Z$, with
$Z\sim\mathcal{N}(0,1)$,
we obtain
\begin{align*}
    \mathbb{E}[(A-s)_+]
    &=
    \sigma
    \mathbb{E}[(Z-z)_+]
    \\
    &=
    \sigma
    \int_z^\infty
    (x-z)\varphi(x)\,dx
    \\
    &=
    \sigma
    \left(
        \varphi(z)
        -
        z\bigl(1-\Psi(z)\bigr)
    \right)
\end{align*}
where we used the identity $\varphi(z)'=-z\varphi(z).$
Using $s=\sigma z$ gives
\begin{equation*}
    \mathbb{E}[\psi_s^+(A)]
    =
    -\frac{\sigma}{2}
    \bigl(
        \varphi(z)+z\Psi(z)
    \bigr).
\end{equation*}
Finally, defining
\(
    h(z)
    :=
    \varphi(z)+z\Psi(z),
\)
we have
\(
    h'(z)=\Psi(z)\geq0.
\)
Since $z\geq0$,
\(
    h(z)
    \geq
    h(0)
    =
    \varphi(0)
    =
    \frac{1}{\sqrt{2\pi}},
\)
and therefore
\begin{equation*}
    \mathbb{E}[\psi_s^+(A)]
    \leq
    -\frac{\sigma}{2\sqrt{2\pi}}.
\end{equation*}

If $s<0$, a similar argument gives
\begin{equation*}
    \frac{1}{\sigma}\mathbb{E}[\psi_s^-(A)]
    =
    \frac{z}{2}
    +\varphi(0)
    -\frac{3}{2}
    \bigl(z\Psi(z)+\varphi(z)\bigr).
\end{equation*}
The right-hand side is maximized at
$z^\star=\Psi^{-1}(1/3)$, yielding
\begin{equation*}
    \mathbb{E}[\psi_s^-(A)]
    \leq
    -\kappa_\star\sigma,
    \quad
    \kappa_\star
    :=
    \frac{3}{2}
    \varphi\!\left(\Psi^{-1}(1/3)\right)
    -\varphi(0)
    \simeq0.146.
\end{equation*}
Hence, $\kappa=0.14$ is valid in both cases. Finally,
$\mathbb{E}\|v\|^2=1$ and~\eqref{eq:taylor_remainder} imply
\begin{equation*}
    \mathbb{E}|X-A|
    \leq
    \frac{L}{2}\delta^2,
\end{equation*}
which proves~\eqref{eq:H_bound}.
\end{proof}

\section*{Acknowledgements}
The authors thank Geovani N. Grapiglia for insightful discussions and valuable feedback.

Generative AI tools (Claude Sonnet 5.5) were used for language polishing and editorial assistance. All scientific and mathematical content was produced by the authors.

\bibliographystyle{IEEEtran}
\bibliography{references}

\end{document}